\documentclass[12pt]{article}
\usepackage[T1]{fontenc}
\usepackage[margin=1in]{geometry}
\usepackage{amsmath,amssymb,amsthm}
\usepackage{booktabs}
\usepackage{url}
\newtheorem{theorem}{Theorem}
\newtheorem{conjecture}{Conjecture}
\newcommand{\wt}{\operatorname{wt}}
\title{Intersection of a longest path and a longest cycle \\in a $k$-connected graph}
\author{Xingzhi Zhan\thanks{E-mail address: \texttt{zhan@math.ecnu.edu.cn}}\\[6pt]
\small Department of Mathematics, East China Normal University, Shanghai 200241, China}
\date{6 December 2026}

\begin{document}
\maketitle
\begin{abstract}
Let $k\ge2$ be an integer. We conjecture that a longest path and a longest cycle in a $k$-connected graph
always have at least $k$ common vertices. We prove this for $2\le k\le7$.
\end{abstract}


\vskip 3mm

\vskip 8mm

\section{Introduction}

We consider finite simple graphs and use standard terminology. The {\it order} of a graph is its number of vertices, and the
{\it size} is its number of edges. We denote by $|G|$, $e(G)$, $V(G)$ and $E(G)$ the order, size, vertex set and edge set of a graph $G$, respectively.
An $s$-cycle is a cycle of length $s$.

A longest path is called a \emph{detour}, and a longest cycle a \emph{cummerbund}.
It seems that the concise term \emph{detour} first appeared in the paper of Kapoor, Kronk and Lick~\cite{kapoor-kronk-lick}
and the term \emph{cummerbund} first appeared in the paper \cite{li-zhan}.

Two classical conjectures relate connectivity to intersections of
detours and of cummerbunds. A conjecture attributed to Scott Smith and
recorded by Gr\"otschel~\cite[Conjecture~5.2]{groetschel} asserts that
any two cummerbunds in a $k$-connected graph, $k\ge2$, have at least
$k$ common vertices. Hippchen~\cite[Conjecture~2.2.4]{hippchen}
proposed the same bound for two detours. It was observed by Guti\'errez and
Valqui~\cite{gutierrez-valqui} that Smith's conjecture implies Hippchen's conjecture.
For recent work on Smith's conjecture, see Ma, Ning and Zhao~\cite{mnz}.

We propose the following conjecture.

\begin{conjecture}\label{conj:mixed}
Let $k\ge2$ be an integer. A detour and a cummerbund in a $k$-connected graph
always have at least $k$ common vertices.
\end{conjecture}

We are unaware of an earlier statement of Conjecture~\ref{conj:mixed}.
We prove it for the following range.

\begin{theorem}\label{thm:main}
Let $k$ be an integer with $2\le k\le7$. If $P$ is a detour and $C$ a cummerbund
in a $k$-connected graph, then $\lvert V(P)\cap V(C)\rvert\ge k$.
\end{theorem}

In Section~\ref{sec:exchange} we prove Theorem~\ref{thm:main}.
The same ideas yield a more involved proof for $k=8$, and the case $k=9$ admits a computer-assisted proof.
Section~\ref{sec:sharpness} shows that the lower bound $k$ in
Conjecture~\ref{conj:mixed} is sharp for every $k\ge2$.

\section{Proof of Theorem~\ref{thm:main}}\label{sec:exchange}

Fix a detour $P$ and a cummerbund $C$, and let $p=e(P)$ and
$c=e(C)$. We have $p\ge c-1$ by opening $C$ at an edge. Also
$c\ge k+1$. Indeed, if $P=v_0\cdots v_p$, all the neighbors of $v_0$
are on $P$. The last of its at least $k$ neighbors closes a cycle
through $v_0$ of length at least $k+1$.

Form a multigraph $G'$ from the given $k$-connected graph $G$ by
adding a new edge $f$ joining the endpoints of $P$ and duplicating each
edge of $E(P)\cap E(C)$. In $G'$, use one copy of each common edge
in $P$ and the other in $C$. Color the edges of $P+f$ red and those
of $C$ blue. We call $P+f$ the red cycle and $C$ the blue cycle.
All other edges of $G'$ are uncolored. Assign weight $w(f)=c-p$ to
$f$ and weight $w(a)=1$ to every other edge $a$ of $G'$.
For any subgraph $F$ of $G'$, define its total weight by
$\wt(F)=\sum_{a\in E(F)}w(a)$. Thus $\wt(P+f)=p+(c-p)=c$
and $\wt(C)=c$. We claim that
\begin{equation}\label{eq:weight}
    \wt(D)\le c\qquad\text{for every cycle $D$ of $G'$.}
\end{equation}
Let $\pi:G'-f\to G$ fix every vertex and send each edge with endpoints
$u,v$ to the unique edge $uv$ of $G$. If $D$ contains
$f$, then $D-f$ has distinct vertices, so $\pi(D-f)$ is a path in
$G$ of length $e(D)-1$. Since $P$ is a longest path in $G$,
$e(D)-1\le p$. Hence
$\wt(D)\le p+(c-p)=c$. Now consider a cycle $D$ not containing $f$.
If $D$ has length two, it consists of two parallel copies of an edge
of $G$, so $\wt(D)=2\le c$. If $D$ has length at least three, then
$\pi(D)$ is a cycle of the same length in $G$. Since $C$ is a longest
cycle in $G$, we have $\wt(D)=e(D)\le c$.

Let $A=V(P+f)=V(P)$, $B=V(C)$, and $S=A\cap B$. Put $t=|S|$
and suppose $t<k$. Since $G$ is $k$-connected, $G-S$ is connected.
Moreover, $|A|=p+1\ge c=|B|\ge k+1$, so both $A\setminus S$ and
$B\setminus S$ are nonempty.

Suppose first that $t=0$. For every $X\subseteq V(G)$ with $|X|\le1$,
the graph $G-X$ is connected, since $k\ge2$, and contains a vertex
of each of $A$ and $B$. Thus no set of at most one vertex meets every
path from $A$ to $B$ in $G$. By the vertex form of Menger's theorem,
$G$ contains two vertex-disjoint paths from $A$ to $B$. Orient each
path from $A$ to $B$ and retain the subpath from the last vertex of
$A$ preceding its first vertex of $B$ to that first vertex of $B$.
The resulting paths $Q_1,Q_2$ are vertex-disjoint, and their internal
vertices lie outside $A\cup B$.

Suppose next that $t=1$, with $S=\{s\}$. Let $Q_1$ be the path of
length zero at $s$. In the connected graph $G-s$, let $Q_2$ be a
shortest path from $A\setminus\{s\}$ to $B\setminus\{s\}$. These sets
are disjoint, so $e(Q_2)\ge1$. An internal vertex of $Q_2$ in either
set would give a shorter path between the two sets. Thus the interior
of $Q_2$ is disjoint from $A\cup B$, and $Q_2$ is disjoint from $Q_1$.

In either case, let $x_i\in A$ and $y_i\in B$ be the endpoints of $Q_i$,
where $x_1=y_1=s$ when $t=1$. Since $Q_1$ and $Q_2$ are disjoint,
$x_1\ne x_2$ and $y_1\ne y_2$. The edge sets of the two
$(x_1,x_2)$-subpaths of the red cycle $P+f$ partition $E(P+f)$.
Their weights therefore sum to $c$, so one of these subpaths, say $R$,
has weight at least $c/2$. Similarly, one of the two
$(y_1,y_2)$-subpaths of the blue cycle $C$, say $L$, has weight at
least $c/2$. The subpaths $R$ and $L$ are vertex-disjoint when $t=0$
and meet only at their common endpoint $s$ when $t=1$. Since no
internal vertex of $Q_1$ or $Q_2$ belongs to $R$ or $L$, the union
$R\cup Q_2\cup L\cup Q_1$ is a simple cycle $D$ in $G'$.
Each edge of the connecting paths has weight one, and $Q_2$ has
positive length in both cases. Consequently,
$$
  \wt(D)=\wt(R)+\wt(L)+e(Q_1)+e(Q_2)\ge c+1,
$$
contrary to~\eqref{eq:weight}. This proves $t\ge2$. Since $t$ is an
integer, the assumption $t<k$ and the hypothesis $k\le7$ give
$t\le k-1\le6$. Hence $2\le t\le6$.

We call the vertices of $S$ \emph{sites}. The sites divide each of the two cycles
$P+f$ and $C$ into $t$ paths, called \emph{tracks}. A track is red or blue according to
the color of its edges. The interiors of the tracks are pairwise
disjoint. Let $H$ be the multigraph on $S$ in which each track is
represented by a distinct edge joining its endpoints. Give this edge the
color and total weight of the track. A \emph{tour} is a Hamilton cycle
of $H$, allowing a two-edge cycle when $t=2$. The edges of each color
form a tour. The \emph{expansion} of a tour $T$ is the subgraph of $G'$
obtained by replacing each edge of $T$ with its corresponding track.
These tracks join consecutive sites in the cyclic order of $T$.
Since their interiors are pairwise disjoint and contain no sites,
their union is a simple cycle in $G'$. Its weight is $\wt(T)$,
since each edge of $T$ has the weight of its track.
The \emph{complement} of $T$ in $H$ is the spanning subgraph $H-E(T)$
with vertex set $S$ and edge set $E(H)\setminus E(T)$.
Here parallel edges of $H$ are distinct elements of $E(H)$.
If this complement is also a tour, the two tours partition $E(H)$,
so their weights sum to $2c$. By~\eqref{eq:weight}, each has weight
at most $c$. Hence each has weight exactly $c$.
Call a track \emph{occupied} if it has an
interior vertex. No tour covers all occupied tracks. Its complement
would then consist of $t$ single edges of weight at most one, so the
tour would weigh at least $2c-t>c$.

To obtain a contradiction, it suffices to find one path $Q$ in $G-S$
to which one of the following two exchanges applies. Write $x,y$ for
the endpoints of $Q$ and $T_1,T_2$ for the distinct tracks containing
$x,y$, respectively, as internal vertices. The choice of $Q$ matters.
For example, if an internal vertex of $Q$ lies on $T_1$, it lies on
the expansion of every tour containing $T_1$. We first give sufficient
conditions for each exchange. For each cyclic order listed below, we then choose $Q$ and verify
the conditions for the resulting tracks.

\begin{itemize}
\item Suppose that $T_1$ and $T_2$ have a common endpoint, and let
$s$ be any common endpoint. Suppose there exist tours $U_1,U_2$
of weight $c$ such that $U_1$ contains $T_1$
and omits $T_2$, while $U_2$ contains $T_2$ and omits $T_1$.
Assume also that no internal vertex of $Q$ lies on the expansion
of either tour. In the expansion of $U_1$, replace the $(s,x)$-subpath
of $T_1$ by the $(s,y)$-subpath of $T_2$ followed by $Q$ from $y$ to $x$.
In the expansion of $U_2$, replace the $(s,y)$-subpath of $T_2$ by
the $(s,x)$-subpath of $T_1$ followed by $Q$ from $x$ to $y$.
These two cycles are simple and have total weight $2c+2e(Q)$,
contrary to~\eqref{eq:weight}.
\item Suppose that $T_1$ and $T_2$ are vertex-disjoint. Denote the
endpoints of $T_1$ by $a_1,a_2$ and those of $T_2$ by $b_1,b_2$.
Suppose that, after labeling these endpoints, $H$ has two Hamilton
paths $R_1,R_2$ such that $R_i$ joins $a_i$ to $b_i$ and neither path
uses the edge representing $T_1$ or the edge representing $T_2$.
Let $\widehat R_i$ be the path in $G'$ obtained by replacing each
edge of $R_i$ by its track. Its weight is $\wt(R_i)$. Suppose that
no internal vertex of $Q$ lies on either expanded path and that
$V(Q)\cap V(T_1)=\{x\}$ and $V(Q)\cap V(T_2)=\{y\}$.

For $i=1,2$, follow $T_1$ from $x$ to $a_i$, then $\widehat R_i$
from $a_i$ to $b_i$, then $T_2$ from $b_i$ to $y$, and finally $Q$
from $y$ to $x$. This gives a simple cycle $D_i$ in $G'$. Indeed,
the two added subpaths of $T_1,T_2$ are disjoint and meet
$\widehat R_i$ only at $a_i,b_i$, respectively, since distinct tracks
have disjoint interiors and no site is internal to a track. The
resulting $(x,y)$-path therefore meets $Q$ only at $x$ and $y$.

A sufficient weight condition for this exchange is
$$
   \wt(R_1)+\wt(R_2)=2c-\wt(T_1)-\wt(T_2).
$$
In this sum a track used by both paths is counted twice. The
$(x,a_1)$- and $(x,a_2)$-subpaths together partition the edges of
$T_1$, and the $(b_1,y)$- and $(b_2,y)$-subpaths partition the edges
of $T_2$. Each cycle also contains $Q$, whose edges have weight one.
Consequently,
$$
  \wt(D_1)+\wt(D_2)
  =\wt(R_1)+\wt(R_2)+\wt(T_1)+\wt(T_2)+2e(Q)
  =2c+2e(Q).
$$
Since $x$ and $y$ belong to the interiors of distinct tracks,
$e(Q)\ge1$. At least one of $D_1,D_2$ thus has weight greater than
$c$, contrary to~\eqref{eq:weight}.
\end{itemize}

Fix a partition of the set of tracks. In each part the red tracks form
the \emph{red side} and the blue tracks form the \emph{blue side}.
Two tracks are \emph{opposite} if they lie on different sides of the
same part. We require that every choice of one side from each part
gives a tour $U$. Choosing the other side in every part gives the
tour $H-E(U)$. Hence every tour obtained in this way has weight $c$.

Some part has an occupied track on each side, since otherwise one
could choose sides to obtain a tour containing every occupied track.
The internal vertices of tracks lie outside $S$, so the connectivity
of $G-S$ gives a path between internal vertices of two such opposite
tracks. Among all such paths, with the part and the tracks allowed to
vary, choose a shortest one, $Q$. Let $B_0$ be the part containing
$T_1,T_2$. If an internal vertex $z$ of $Q$ lay on a track of $B_0$,
then the subpath from $z$ to the endpoint on the opposite side of
$B_0$ would be a shorter choice. If $Q$ met both sides of another
part, the subpath between two such vertices would likewise be a
shorter choice, since neither is an endpoint of $Q$. Thus the
interior of $Q$ misses every track of $B_0$, and in every other part
at least one side is disjoint from $Q$.

To construct $U_1$ and $U_2$, choose in every part other than $B_0$
the same side disjoint from $Q$ for both tours. In $B_0$, choose for
$U_1$ the side containing $T_1$ and for $U_2$ the side containing
$T_2$. Since $T_1$ and $T_2$ are opposite, each tour contains its
specified track and omits the other. Both tours have weight $c$ by the
preceding argument, and no internal vertex of $Q$ lies on the expansion
of either tour. Thus, if $T_1$ and $T_2$ share a site, all hypotheses
of the first exchange hold.

Unless stated otherwise, pair red tracks with blue tracks having the
same endpoints. In the resulting partition, each such pair is a part
and is called a \emph{doubled edge} of $H$. If any tracks remain,
call them \emph{singles} and put them in one additional part. The side
chosen in this part determines the cyclic order when singles are present. Either track of a parallel pair joins
the same two sites. The two tracks of a pair have equal weight,
since interchanging them between the red and blue tours gives two
complementary tours. Thus, for disjoint opposite singles $T_1,T_2$, it suffices to
exhibit two Hamilton paths $R_i=u_{i,1}\cdots u_{i,t}$ $(i=1,2)$ on the sites. Each path must join an endpoint
of $T_1$ to an endpoint of $T_2$, and all four endpoints must be used ($|\{u_{1,1},u_{1,t},u_{2,1},u_{2,t}\}|=4$).
Together the paths must use exactly the multiset of unordered endpoint
pairs of the tracks remaining after $T_1$ and $T_2$ are deleted.
This last condition gives the required weight sum, since the red and
blue tours have total weight $2c$. At a doubled edge the two tracks have
equal weight, so both paths may use the same copy disjoint from $Q$
if necessary.
If the interior of $Q$ misses every track and $T_i$ belongs to a
parallel pair, the same test applies using the other track of that
pair on the site paths.

The \emph{red order} and the \emph{blue order} are the cyclic orders
of the sites on the red and blue cycles, respectively. Label the sites
$0,1,\ldots,t-1$ in red order. The table lists the blue orders up to
rotations and reflections of the red order. Each subscript gives the
number of unoriented labeled orders represented by that entry.
$$
\begin{array}{c@{\qquad}l}
\toprule
t&\text{Blue cyclic orders}\\\midrule
2&01_{1}\\
3&012_{1}\\
4&0123_{1},\ 0132_{2}\\
5&01234_{1},\ 01243_{5},\ 01342_{5},\ 02413_{1}\\
6&012345_{1},\ 012354_{6},\ 012453_{12},\ 012543_{3},\ 013254_{6},\ 013524_{6},\\
 &013542_{6},\ 014253_{6},\ 014352_{6},\ 014523_{2},\ 015342_{3},\ 024153_{3}\\
\bottomrule
\end{array}
$$
Here is a way to check exhaustiveness by hand. A word is read
cyclically in either direction. To normalize it, try each starting
site, subtract its label modulo $t$, allow either sign for all the
labels, and keep the lexicographically least reading. Each displayed
word is already its least reading, so different entries have distinct
orbits. Its subscript is found by applying $i\mapsto a+i$ and
$i\mapsto a-i$ and counting distinct edge sets. For example,
the blue order $013524$ has just one pair of consecutive sites in
common with the red order, namely $01$, and its only nonidentity
symmetry is $i\mapsto1-i$, giving $12/2=6$ orders. For each
$t\ge3$ the subscripts sum to $(t-1)!/2$, as required.

For two sites, pair the two red tracks with the two blue tracks in
either order. Then $T_1$ and $T_2$ share a site for every choice
of $Q$. For identical orders
with $t\ge3$, every part is a parallel pair. In orders $0132$,
$01243$, $012354$, and $012543$, the red and blue singles are two
different perfect matchings on the same four sites. Every pair of
opposite singles is therefore incident. These cases are settled.

The table below handles the remaining ordinary cases. An entry gives
the tracks $T_1,T_2$ and the two paths for the second exchange. After interchanging red and blue, the relabeling $014253$ takes
the four rows for $013524$ to the case $014253$, and the relabeling
$102534$ takes the two rows for $013542$ to the case $014352$.
Each relabeling is written as the list of images of $0,1,\ldots,5$.
$$
\begin{array}{c@{\qquad}cc@{\qquad}cc}
\toprule
\text{Blue order}&T_1&T_2&\text{First path}&\text{Second path}\\\midrule
01342&40&13&01243&43201\\
02413&01&24&02134&14032\\\midrule
012453&05&24&012354&543012\\
013524&05&13&012543&532401\\
      &05&24&532104&013452\\
      &23&04&350124&254310\\
      &34&25&423105&354012\\
013542&05&13&012453&543201\\
      &12&35&105423&201345\\
024153&05&24&012354&514302\\
      &05&14&530124&023451\\
\bottomrule
\end{array}
$$
To check a row, first verify that each word lists every site once
and joins an endpoint of $T_1$ to an endpoint of $T_2$, using all four
endpoints $u_{1,1},u_{1,t},u_{2,1},u_{2,t}$ between the two words. Then delete $T_1$ and $T_2$ and compare
the remaining edge multiplicities with the consecutive pairs in the words.
In the first row, for example, the paths join $0$ to $3$ and $4$ to $1$.
Together they use $01$ and $34$ twice each, and $12,24,23,02$ once each. To check coverage, strike out the blue
singles incident to each red single. For $01342$ and $012453$
only the displayed pair remains. For $013524$ and $013542$ take
also the reflections $i\mapsto1-i$ and $i\mapsto5-i$, respectively.
For $02413$, the graph $H$ is $K_5$, so all pairs of disjoint
edges are equivalent. For $024153$, it is the complete tripartite
graph with parts $\{0,4\},\{1,3\},\{2,5\}$. Two disjoint
edges use either two or three parts, giving the two displayed rows.
In these last two orders every track is single, so the interior of
$Q$ misses every track. Thus every automorphism of the underlying
uncolored graph of $H$ preserves the path test.

For $015342$, each of the doubled edges $01,34$ forms a part consisting
of its two parallel tracks. Partition the singles into two further
parts, one consisting of the edges from $\{2,5\}$ to $\{0,1\}$ and
the other of the edges from $\{2,5\}$ to $\{3,4\}$. In each of these
two parts the red tracks form one perfect matching and the blue tracks
form the other. A matching from the first part and a copy of $01$ give
a path from $2$ to $5$. A matching from the second part and a copy of
$34$ give a path back. Thus each choice of sides gives a tour, and
every pair of opposite tracks shares a site.

For the next two orders we also use the following choice of $Q$.
Suppose that the tracks are partitioned into two families, each
containing an occupied track. Since $G-S$ is connected, we may choose
a shortest path in $G-S$ joining an internal vertex of a track in one
family to an internal vertex of a track in the other, minimizing over
both endpoint tracks. No internal vertex of this path lies on any
track. Indeed, from such a vertex the subpath to the endpoint in the
other family would be a shorter choice.

For $014523$, the singles form the hexagon $052143$, with doubled
diameters $01,23,45$. The hexagon is a tour, so some diameter is
occupied. If only diameters are occupied, the part of the ordinary
partition with occupied tracks on both sides must be a doubled
diameter. Its red and blue tracks share both endpoints, so the first
exchange applies. Otherwise apply the preceding shortest-path choice
with the diameter tracks as one family and the singles as the other.
Write $T_1$ for the resulting diameter track and $T_2$ for the single.
If $T_1$ and $T_2$ share a site, use the ordinary partition.
The parallel pair containing $T_1$ and the part containing the singles
are distinct. Choose the side containing $T_1$ in the former and the
side omitting $T_2$ in the latter. Complete these choices to a tour
$U_1$ and let $U_2=H-E(U_1)$. Both have weight $c$, so the first
exchange applies. If the tracks are disjoint, hexagon
symmetry gives the first row below.

For $013254$, two triangles $054$ and $123$ are joined by
$01,52,43$, with $01,45,23$ doubled. Let
$\mathcal{A}=\{05,04,12,13\}$. The tour $052134$ contains $\mathcal{A}$, so some
track outside $\mathcal{A}$ is occupied. If none in $\mathcal{A}$ is occupied, use
the ordinary partition. The only disjoint pair of opposite singles
that can remain is $43,25$. Otherwise apply the same shortest-path
choice to the tracks in $\mathcal{A}$ and the tracks outside $\mathcal{A}$, with $T_1$ in
$\mathcal{A}$ and $T_2$ outside $\mathcal{A}$. If $T_1$ and $T_2$ share a
site, use the ordinary partition to choose a tour $U_1$ containing
$T_1$ and omitting $T_2$. If $T_2$ belongs to a parallel pair, choose
its other copy in that part. If $T_2$ is a single, then it is $25$ or
$43$ and differs in color from every incident member of $\mathcal{A}$. In this
case the side containing $T_1$ already omits $T_2$. In either case
$U_2=H-E(U_1)$ contains $T_2$ and omits $T_1$, and both tours have
weight $c$. The first exchange therefore applies. If $T_1$ and
$T_2$ are disjoint, the symmetries $(0\,1)(5\,2)(4\,3)$ and
$(5\,4)(2\,3)$ let us take $T_1=05$. The only choices for $T_2$
disjoint from $05$ are $23$ and $43$.
$$
\begin{array}{c@{\qquad}cc@{\qquad}cc}
\toprule
\text{Blue order}&T_1&T_2&\text{First path}&\text{Second path}\\\midrule
014523&01&25&105432&032145\\
013254&05&23&012543&540132\\
      &05&43&540123&013254\\
      &43&25&450132&321045\\
\bottomrule
\end{array}
$$
These four pairs of paths give the second exchange. Thus $t<k$ leads
to a contradiction in every case, proving Theorem~\ref{thm:main}.
\hfill$\square$

\section{Sharpness of Conjecture~\ref{conj:mixed}}\label{sec:sharpness}

Fix an integer $k\ge2$. For the bipartite example, take the complete
bipartite graph $G=K_{k,\,2k+1}$ with parts
$$
    A=\{a_1,\ldots,a_k\},\qquad
    B=\{b_0,\ldots,b_k\}\cup\{d_1,\ldots,d_k\}.
$$
For the nonbipartite example, add the single edge $a_1a_2$ to $G$.
This creates the triangle $a_1a_2b_0a_1$. Both graphs have connectivity
exactly $k$. Deleting fewer than $k$ vertices leaves a vertex in each
part and all edges between the surviving parts, so the remaining graph
is connected. Deleting $A$ leaves $2k+1$ isolated vertices.

In both graphs $B$ is independent. Along a path $R$, each vertex of $B\cap V(R)$
except possibly the first vertex of the path has a distinct predecessor
in $A$. Along a cycle $D$, every vertex of $B\cap V(D)$ has such a predecessor.
Thus a path using $r$ vertices of $A$ has at most $2r+1$ vertices
in total, and a cycle using $r$ vertices of $A$ has at most $2r$.
Since $r\le k$, the resulting bounds are $2k+1$ and $2k$,
respectively. In each graph they are attained by the pair
$$
\begin{aligned}
    P &= b_0\,a_1\,b_1\,\cdots\,a_k\,b_k,\\
    C &= a_1\,d_1\,\cdots\,a_k\,d_k\,a_1.
\end{aligned}
$$
Every detour and every cummerbund must therefore contain all
of $A$. The displayed pair shares precisely these $k$ vertices,
since $P$ uses only the $b_i$ from $B$ and $C$ uses only the $d_i$.

\section*{\normalsize Declaration of AI Use}

ChatGPT was used to assist in developing and checking the proofs.

\end{document}